\documentclass{article}
\usepackage{amsmath}
\usepackage{amsmath,amssymb,latexsym,color}
\usepackage[mathscr]{eucal}
\newtheorem{thm}{Theorem}[section]

\newtheorem{lemma}[thm]{Lemma}
\newtheorem{cor}[thm]{Corollary}
\newtheorem{defin}[thm]{Definition}

\newtheorem{example}{Example}[section]

\newcommand{\proof}{{\it Proof.\quad}}
\newcommand{\qed}{\hfill\Box\medskip}

\usepackage{CJK}
\begin{document}

\renewcommand{\baselinestretch}{1.2}

\title{\bf Representations of  bilinear forms by bilinear forms in a finite commutative ring}

\author{
Jun Guo\thanks{E-mail address: guojun$_-$lf@163.com}\;\quad Wei Jiang \quad Junli Liu \quad Lingyu Wan\\
{\footnotesize Department of Mathematics, Langfang Normal University, Langfang  065000,  China} }
 \date{ }
 \maketitle

\begin{abstract}
 As a generalization of representations of a bilinear  form by another  bilinear  form  in a finite field,
 we study the same representations  in a finite commutative ring, and obtain formulas for the number of the representations under certain conditions.

\medskip
\noindent {\em AMS classification}: 05E15

 \noindent {\em Key words}: Commutative ring, bilinear form,  representation

\end{abstract}

\section{Introduction}

In 1955, Hodges \cite{Hodges2} studied representations of a bilinear form by another
bilinear form in a finite field. Wan \cite{Wan} studied the same representations
and obtained formulas for the number of the representations using a matrix method.
When the rank of the matrix is constrained, Hodges \cite{Hodges} also studied representations of a bilinear form by another bilinear  form in a finite field; Wei and Zheng \cite{Wei} studied the same representations and obtained formulas for the number of representations using a matrix method.
As a generalization of these research works, we  consider representations of a bilinear form by another bilinear  form in a finite commutative ring.

Let $R$ be a finite commutative ring and $R^\ast$ denote its unit group. Throughout the paper,
$R$ always contains the identity $1\not=0$.
Let $R^{m\times n}$ be the set of all $m\times n$ matrices over $R$, and $R^{n}=R^{1\times n}$.
A matrix in $R^n$ is also called an $n$-dimensional row vector  over $R$.
 Let $I_r$ ($I$ for short) be the $r\times r$ identity matrix, $0_{m,n}$ ($0$ for short) the $m\times n$ zero matrix and $0_n=0_{n,n}$,
  and $\det(X)$ the determinant of a square matrix $X$ over $R$.
  Let $I^{m\times n}_r$ denote the block diagonal matrix ${\rm diag}(I_r,0_{m-r,n-r})$.
  The set of all $n\times n$ invertible matrices forms a group under matrix multiplication, called the {\it general linear group} of degree $n$ over $R$ and denoted by $GL_n(R)$.
  Let $A,B\in R^{m\times n}$. If there is an $(S,T)\in GL_m(R)\times GL_n(R)$
 such that $SAT=B$, we say that $A$ is {\it equivalent} to $B$.

Let $A\in R^{m\times n}$ be a nonzero matrix.  By Cohn's definition \cite{Cohn2}, the {\it inner rank} of $A$,
denoted by ${\rm ir}(A)$, is the smallest integer $r$ such that $A=BC$ where $B\in R^{m\times r}$ and $C\in R^{r\times n}$.
The inner rank of the zero matrix is defined to be 0.  For matrices $A\in R^{m\times n}$ and $B\in R^{n\times s}$, from \cite{Cohn,Cohn2}, we have
\begin{eqnarray}
&&0\leq{\rm ir}(A)\leq\min\{m,n\}; \label{eqna1}\\
&&{\rm ir}(A)= {\rm ir}(SAT),\;\hbox{where}\;(S,T)\in GL_m(R)\times GL_n(R);\label{eqna2}\\
&&{\rm ir}(AB)\leq\min\{{\rm ir}(A),{\rm ir}(B)\}. \label{eqna3}
\end{eqnarray}

 Let $A\in R^{m\times n}$. We define $I_0(A) = R$ and $I_k(A)$ to be the ideal of $R$
generated by all $k\times k$ minors of $A$ for $1\leq k\leq\min\{m,n\}$.
Let $\hbox{Ann}_{R}(I_k(A)) =\{x\in R:xa=0\;\hbox{for all}\;a\in I_k(A)\}$ denote the annihilator of $I_k(A)$.
By McCoy's definition \cite{McCoy},  the {\it McCoy rank} of $A$, denoted by $\hbox{rk}(A)$, is
$\max\{k : \hbox{Ann}_{R}(I_k(A)) =\{0\}\}.$
For matrices $A\in R^{m\times n}$ and $B\in R^{n\times s}$, from \cite{Brown}, we have
\begin{eqnarray}
&&0\leq {\rm rk}(A)\leq\min\{m,n\}; \label{eqna4}\\
&&{\rm rk}(A)= {\rm rk}(SAT),\;\hbox{where}\;(S,T)\in GL_m(R)\times GL_n(R);\label{eqna5}\\
&&{\rm rk}(AB)\leq\min\{{\rm rk}(A),{\rm rk}(B)\}. \label{eqna6}
\end{eqnarray}

Next, we introduce representations of a bilinear form
by another bilinear form in $R$.

Let ${\cal B}_{R}^{m\times n}$ denote the set of all matrices $X\in R^{m\times n}$ with ${\rm ir}(X)={\rm rk}(X)$
and ${\cal B}_{R}^{m\times n}(r)$ denote the set of all matrices $X\in{\cal B}_{R}^{m\times n}$ with $r={\rm ir}(X)={\rm rk}(X)$
for all $0\leq r\leq \min\{m,n\}$.

\begin{defin}\label{def1.1}\rm
Let $A\in {\cal B}_{R}^{m\times n}$ and $B\in {\cal B}_{R}^{t\times u}$.
Denote by $n^{(b)}_{t\times m,u\times n}(A,B;R)$ the number of pairs $(X,Y)\in R^{t\times m}\times R^{u\times n}$ such that
$XAY^{\top}=B,$ where $Y^{\top}$ is the transpose of $Y$.
Stated geometrically, $n^{(b)}_{t\times m,u\times n}(A,B;R)$ is the number of representations
of the bilinear form $(x_1,x_1,\ldots,x_t)B(y_1,y_2,\ldots,y_u)^{\top}$ by the bilinear form $(z_1,z_2,\ldots,z_m)A(w_1,w_2,\ldots,w_n)^{\top}$ in $R$. In particular, if $R$ is the finite field $\mathbb{F}_q$, then $n^{(b)}_{t\times m,u\times n}(A,B;\mathbb{F}_q)$
is $n^{(b)}_{t\times m,u\times n}(A,B)$ in \cite{Wan}.
\end{defin}

\begin{defin}\label{def1.2}\rm
Let $A\in {\cal B}_{R}^{m\times n}$ and $B\in {\cal B}_{R}^{t\times u}$.
Denote by $\widetilde{n}^{(b)}_{t\times m,u\times n}(A,B;R;k_1,k_2)$ the number of pairs
$(X,Y)\in {\cal B}_{R}^{t\times m}(k_1)\times {\cal B}_R^{u\times n}(k_2)$ such that
$XAY^{\top}=B.$ In particular, if $R$ is the finite field $\mathbb{F}_q$,
then $\widetilde{n}^{(b)}_{t\times m,u\times n}(A,B;\mathbb{F}_q;k_1,k_2)$
is determined  in \cite{Wei}.
\end{defin}

In this paper, we study representations of a bilinear form by another bilinear form in $R$ using a matrix method.
The structure is as follows.
 In Section~2, we recall some results about matrices and subspaces over $R$, and obtain three useful results
 for later references (Lemmas~\ref{lemma2.6}-\ref{lemma4.1}) .
 In Section~3, we  describe the orbits of matrices in ${\cal B}_{R}^{m\times n}$ under the action of $GL_m(R)\times GL_{n}(R)$
and determine the lengths of the orbits (Theorem~\ref{lemma3.2}). Using these results, we study representations of a bilinear form by another bilinear form in $R$  and obtain formulas for $n^{(b)}_{t\times m,u\times n}(A,B;R)$ under certain conditions (Theorem~\ref{lemma3.7} and Corollary~\ref{lemma3.8}). In Section~4, we determine the number of subspace pairs of type $(k_1,k_2;m,s)$ in $R^m$ (Corollary~\ref{lemma4.5}).  Using this result, we obtain formulas for $\widetilde{n}^{(b)}_{t\times m,u\times m}(I_m,I^{t\times u}_s;R;k_1,k_2)$ (Theorem~\ref{lemma5.2}).

\section{Preliminaries}
In this section, we recall some results about matrices and subspaces over the commutative ring $R$, and obtain three useful lemmas,
see Lemmas~\ref{lemma2.6}-\ref{lemma4.1}.

It is well known that $R$ is a product
of local rings (cf. \cite{Atiyah}). Write
$$(R,+,\cdot)=(R_1\times R_2\times\cdots\times R_\ell,+,\cdot),$$
where $R_1,R_2,\ldots,R_\ell$ are local rings  with maximal ideals $M_1, M_2,\ldots, M_\ell$, respectively.
For $A\in R^{m\times n}$ and $B\in R^{n\times m}$, if $AB=I_m$, we say that $A$ has
a {\it right inverse} and $B$ is a right inverse of $A$.
The free module $R^{n}$ of rank $n$ is called the $n$-dimensional {\it row vector space} over $R$. Let $\alpha_i\in R^{n}$ for all $i\in[m]$.
The vector subset $\{\alpha_1,\alpha_2,\ldots,\alpha_m\}$ is called {\it unimodular} if the matrix
$(\alpha_1^{\top}, \alpha_2^{\top}, \ldots, \alpha_m^{\top})^{\top}$
has a right inverse.

\begin{lemma}\label{lemma2.4}{\rm(See \cite[Lemma~2.9]{Guo}).}
Let $m\leq n$ and $A=(\alpha_1^{\top},\alpha_2^{\top},\ldots,\alpha_m^{\top})^{\top}\in R^{m\times n}$. Then the following statements are equivalent.
\begin{itemize}
\item[\rm(i)]
${\rm rk}(A)=m$.

\item[\rm(ii)]
$\{\alpha_1,\alpha_2,\ldots,\alpha_m\}$ is  linearly independent.

\item[\rm(iii)]
There exists an $S\in GL_n(R)$ such that
$AS=(I_m,0_{m,n-m})$.

\item[\rm(iv)]
$\{\alpha_1,\alpha_2,\ldots,\alpha_m\}$ is unimodular.
\end{itemize}
\end{lemma}

\begin{lemma}\label{lemma2.5}{\rm(See \cite[Lemma~2.11]{Guo}).}
Let $m\leq n$ and $\alpha_1,\alpha_2,\ldots,\alpha_m\in R^{n}$.
If $\{\alpha_1,\alpha_2,\ldots,\alpha_m\}$ is linearly independent, then $\{\alpha_1,\alpha_2,\ldots,\alpha_m\}$
can be extended to a  unimodular basis of $R^{n}$.
\end{lemma}

Let $V\subseteq R^{n}$ be an $R$-module. A {\it largest unimodular vector subset}
of $V$ is a unimodular vector subset of $V$ which has maximum number of vectors. The
{\it dimension} of $V$, denoted by $\dim(V)$, is the number of vectors in a largest unimodular
vector subset of $V$. If an $R$-module $X$ of $R^{n}$  has a unimodular basis with $m$ vectors, then $X$ is
called an $m$-{\it subspace} of $R^{n}$. We define the $0$-subspace to be $\{0_{1,n}\}$.
Let $A=(\alpha_1^{\top},\alpha_2^{\top},\ldots,\alpha_m^{\top})^{\top}\in R^{m\times n}$
and $P=\langle\alpha_1,\alpha_2,\ldots,\alpha_m\rangle$ denote the $R$-module generated by $\alpha_1,\alpha_2,\ldots,\alpha_m$.
If  $P$  is a subspace of $R^{n}$, we call $A$ an $m\times n$ {\it matrix representation} of  $P$.
In particular, if $P$ is an $m$-subspace of $R^{n}$,  we call $A$  a {\it matrix representation} of $P$ and
write $P = A$.

\begin{lemma}\label{lemma2.6}
Let $0\leq r\leq\min\{m,n\}$ and $A=(\alpha_1^{\top},\alpha_2^{\top},\ldots,\alpha_m^{\top})^{\top}\in R^{m\times n}$. Then
$A\in{\cal B}_R^{m\times n}(r)$ if and only if $\langle\alpha_1,\alpha_2,\ldots,\alpha_m\rangle$ is an $r$-subspace of $R^n$.
\end{lemma}
\proof Suppose that $X=\langle\alpha_1,\alpha_2,\ldots,\alpha_m\rangle$ is an $r$-subspace of $R^n$.
Let $\{\beta_1,\beta_2,\ldots,\beta_r\}$ be a unimodular basis of $X$.
Write $B=(\beta_1^{\top},\beta_2^{\top},\ldots,\beta_r^{\top})^{\top}$.  Then $B\in{\cal B}_R^{r\times n}(r)$ and there exists some $(C,D)\in R^{r\times m}\times R^{m\times r}$
such that $CA=B$ and $DB=A$, which implies  $CDB=B$. By Lemma~\ref{lemma2.4}, there exists some $B'\in R^{n\times r}$ such that $BB'=I_r$,
which implies $CD=I_r$. From (\ref{eqna1}), (\ref{eqna3}), (\ref{eqna4}) and (\ref{eqna6}),
we deduce  $(C,D)\in{\cal B}_R^{r\times m}(r)\times {\cal B}_R^{m\times r}(r)$, which implies $A\in{\cal B}_R^{m\times n}(r)$ by $CA=B$ and $DB=A$.

Conversely, suppose $A\in{\cal B}_R^{m\times n}(r)$.
Since $r={\rm ir}(A)$, there exist $A_1\in R^{m\times r}$ and
$A_2\in R^{r\times n}$ such that $A=A_1A_2$.
Since $r={\rm rk}(A)$, from ({\ref{eqna4}) and (\ref{eqna6}), we deduce  $r={\rm rk}(A_1)={\rm rk}(A_2)$. So,
$(A_1,A_2)\in {\cal B}_R^{m\times r}(r)\times{\cal B}_R^{r\times n}(r)$.
By Lemmas~\ref{lemma2.4} and~\ref{lemma2.5}, there exists some $B_1\in R^{m\times(m-r)}$ such that $(A_1,B_1)\in GL_m(R)$.
Then $$A=A_1A_2=(A_1,B_1)\left(\begin{array}{c}
A_2\\ 0_{m-r,n}
\end{array}\right),$$
which implies that $\langle\alpha_1,\alpha_2,\ldots,\alpha_m\rangle$ is the $r$-subspace of $R^n$ generated by the rows of $A_2$. $\qed$

\begin{lemma}\label{lemma3.1}
Let $A\in {\cal B}_{R}^{m\times n}(r)$, where $0\leq r\leq\min\{m,n\}$.
Then $A$ is equivalent to $I^{m\times n}_r$.
\end{lemma}
\proof Since $r={\rm ir}(A)$, there exist $B\in R^{m\times r}$ and
$C\in R^{r\times n}$ such that $A=BC$.
Since $r={\rm rk}(A)$, from ({\ref{eqna4}) and (\ref{eqna6}), we deduce that $r={\rm rk}(B)={\rm rk}(C)$.
By Lemma~\ref{lemma2.4}, there exist $S\in GL_m(R)$ and $T\in GL_n(R)$ such that
$$SB=\left(\begin{array}{c}
I_r\\ 0_{m-r,r}\end{array}\right),\quad
CT=\left(\begin{array}{cc}
I_r & 0_{r,n-r}\end{array}\right).$$
So, $SAT=SBCT=I^{m\times n}_r,$
as desired. $\qed$

Let $P$ and $Q$ be $k_1$-subspace and $k_2$-subspace  of $R^m$, respectively.
A subspace pair $(P,Q)$ in $R^m$ is said to be {\it type} $(k_1,k_2;m,s)$, if $PI_mQ^{\top}$ is equivalent to $I^{k_1\times k_2}_s$.
Denote the set of all subspace pairs of type $(k_1,k_2;m,s)$ in $R^m$ by ${\cal M}_R(k_1,k_2;m,s)$.
Let $$G=\{(T,(T^{\top})^{-1}): T\in GL_m(R)\}.$$

\begin{lemma}\label{lemma4.1}
The set ${\cal M}_R(k_1,k_2;m,s)$ is nonempty if and only if $0\leq s\leq\min\{k_1,k_2\}$ and $k_1+k_2-s\leq m$. Moreover, if ${\cal M}_R(k_1,k_2;m,s)$ is nonempty,
then it forms an orbit of subspace pairs in $R^m$ under the action of $G$.
\end{lemma}
\proof Suppose $0\leq s\leq\min\{k_1,k_2\}$ and $k_1+k_2-s\leq m$. Choose
$$P_0=\bordermatrix{ &\hbox{\footnotesize{$s$}}  &\hbox{\footnotesize{$k_1-s$}}
&\hbox{\footnotesize{$k_2-s$}} &\hbox{\footnotesize{$\tau$}}\cr
&I & 0 & 0 & 0 \cr
& 0 & I & 0 & 0}\hspace{-3pt}
{\footnotesize\begin{array}{c}
 s \\ k_1-s
\end{array}},\quad
Q_0=\bordermatrix{ &\hbox{\footnotesize{$s$}}  &\hbox{\footnotesize{$k_1-s$}}
&\hbox{\footnotesize{$k_2-s$}} &\hbox{\footnotesize{$\tau$}}\cr
&I & 0 & 0 & 0 \cr
& 0 & 0 & I & 0}\hspace{-3pt}
{\footnotesize\begin{array}{c}
 s \\ k_2-s
\end{array}},$$
where $\tau=m-k_1-k_2+s$. Then $(P_0,Q_0)\in{\cal M}_R(k_1,k_2;m,s)$.
Conversely, suppose $(P,Q)\in{\cal M}_R(k_1,k_2;m,s)$.
By Lemma~\ref{lemma3.1}, there exist
$(A,B)\in GL_{k_1}(R)\times GL_{k_2}(R)$ such that
$API_mQ^{\top}B^{\top}=I^{k_1\times k_2}_s,$
where $0\leq s\leq \min\{k_1,k_2\}$.
We assert that there exist $C\in R^{(m-k_1)\times m}$ and $D\in R^{(m-k_2)\times m}$ such that
\begin{equation}\label{new3}
\left(\begin{array}{c}
AP \\ C
\end{array}\right)I_m\left(\begin{array}{c}
BQ \\ D
\end{array}\right)^{\top}=\left(\begin{array}{cccc}
I_s &   &   &   \\
  & 0_{k_1-s,k_2-s} & I_{k_1-s} &  \\
 & I_{k_2-s}& 0_{k_2-s,k_1-s} &   \\
  &   &   & I_{\tau}
\end{array}\right),
\end{equation}
where $\tau=m-k_1-k_2+s\geq 0$.
From Lemma~\ref{lemma2.5}, we deduce that there exist $\widetilde{C}\in R^{(m-k_1)\times m}$ and $\widetilde{D}\in R^{(m-k_2)\times m}$ such that
$$\left(\begin{array}{c}
AP\\ \widetilde{C}
\end{array}\right),
\left(\begin{array}{c}
BQ\\ \widetilde{D}
\end{array}\right)\in GL_m(R).$$
Then
$$M:=\left(\begin{array}{c}
AP\\ \widetilde{C}
\end{array}\right)I_m
\left(\begin{array}{c}
BQ\\ \widetilde{D}
\end{array}\right)^{\top}=
\left(\begin{array}{ccc}
I_s & 0_{s,k_2-s} & E_1  \\
0_{k_1-s,s} & 0_{k_1-s,k_2-s} & E_2\\
F_1& F_2& \widetilde{C}\widetilde{D}^\top
\end{array}\right),$$
where $AP\widetilde{D}^{\top}=(E_1^{\top},E_2^{\top})^{\top}$ and $\widetilde{C}(BQ)^{\top}=(F_1,F_2)$.
Write
$$S_1=\left(\begin{array}{ccc}
I_s &  &   \\
 & I_{k_1-s} & \\
-F_1& & I_{m-k_1}
\end{array}\right), \quad
T_1=\left(\begin{array}{ccc}
I_s &  &  \\
 & I_{k_2-s} & \\
-E_1^{\top}& & I_{m-k_2}
\end{array}\right).$$
Then
$$S_1MT_1^{\top}
=\left(\begin{array}{ccc}
I_s & 0_{s,k_2-s} & 0_{s,m-k_2}  \\
0_{k_1-s,s} & 0_{k_1-s,k_2-s} & E_2\\
0_{m-k_1,s}& F_2& \widetilde{C}\widetilde{D}^{\top}-F_1E_1
\end{array}\right).$$
Since $S_1MT_1^{\top}$ is invertible, by Lemma~\ref{lemma2.4}, ${\rm rk}(E_2)=k_1-s,{\rm rk}(F_2)=k_2-s$ and there exists some
$(S_2,T_2^{\top})\in GL_{m-k_1}(R)\times GL_{m-k_2}(R)$ such that
$$S_2F_2=\left(\begin{array}{c}
I_{k_2-s} \\ 0_{\tau,k_2-s}
\end{array}\right), \quad E_2T_2^{\top}=(I_{k_1-s},0_{k_1-s,\tau}),$$
where $\tau=m-k_1-k_2+s\geq0$.
Then
$$\left(\begin{array}{cc}
I_{k_1} & \\ & S_2
\end{array}\right)S_1MT_1^{\top}
\left(\begin{array}{cc}
I_{k_2} & \\ & T_2
\end{array}\right)^{\top}\\
=\left(\begin{array}{cccc}
I_s &   &   &   \\
  & 0_{k_1-s,k_2-s} & I_{k_1-s} & 0_{k_1-s,\tau}\\
 & I_{k_2-s}& H_1 &H_2\\
  & 0_{\tau,k_2-s} & H_3 & H_4
\end{array}\right),
$$
where $$S_2(\widetilde{C}\widetilde{D}^{\top}-F_1E_1)T_2^{\top}
=\left(\begin{array}{cc}
H_1 & H_2 \\ H_3 & H_4
\end{array}\right).$$
Write $$S_3=\left(\begin{array}{cccc}
I_s &  &  & \\
 & I_{k_1-s} & & \\
& -H_1 & I_{k_2-s} & \\
& -H_3 && I_{\tau}
\end{array}\right), \quad
T_3=\left(\begin{array}{cccc}
I_s &  & &  \\
 & I_{k_2-s} &  &  \\
  & & I_{k_1-s} &\\
  &-H_2^{\top}&& I_{\tau}
\end{array}\right).$$
Then
$$S_3\left(\begin{array}{cc}
I_{k_1} & \\ & S_2
\end{array}\right)S_1MT_1^{\top}
\left(\begin{array}{cc}
I_{k_2} & \\ & T_2
\end{array}\right)^{\top}T_3^{\top}
=\left(\begin{array}{cccc}
I_s &   &   &   \\
  & 0_{k_1-s,k_2-s} & I_{k_1-s} &  \\
 & I_{k_2-s}& 0_{k_2-s,k_1-s} &   \\
  &   &   & H_4
\end{array}\right),$$
where $H_4\in GL_{\tau}(R)$.
Let
\begin{eqnarray*}
\left(\begin{array}{c}
AP \\ C
\end{array}\right)&=&\left(\begin{array}{cc}
I_{m-\tau} & \\ & H_4^{-1}
\end{array}\right)
S_3\left(\begin{array}{cc}
I_{k_1} & \\ & S_2
\end{array}\right)S_1
\left(\begin{array}{c}
AP\\ \widetilde{C}
\end{array}\right),\\
\left(\begin{array}{c}
BQ \\ D
\end{array}\right)&=&
T_3\left(\begin{array}{cc}
I_{k_2} & \\ & T_2
\end{array}\right)T_1
\left(\begin{array}{c}
BQ\\ \widetilde{D}
\end{array}\right).
\end{eqnarray*}
Then $$\left(\begin{array}{c}
AP \\ C
\end{array}\right)I_m\left(\begin{array}{c}
BQ \\ D
\end{array}\right)^{\top}=\left(\begin{array}{cccc}
I_s &   &   &   \\
  & 0_{k_1-s,k_2-s} & I_{k_1-s} &  \\
 & I_{k_2-s}& 0_{k_2-s,k_1-s} &   \\
  &   &   & I_{\tau}
\end{array}\right).$$
This proves our assertion. So, $0\leq s\leq\min\{k_1,k_2\}$ and $k_1+k_2-s\leq m$.
From (\ref{new3}), we deduce that
$$T=\left(\begin{array}{c}
AP \\ C
\end{array}\right),\quad T^{-1}=\left(\begin{array}{c}
BQ \\ D
\end{array}\right)^{\top}\left(\begin{array}{cccc}
I_s &   &   &   \\
  & 0_{k_1-s,k_2-s} & I_{k_1-s} &  \\
 & I_{k_2-s}& 0_{k_2-s,k_1-s} &   \\
  &   &   & I_{\tau}
\end{array}\right)^{\top}\in GL_m(R)$$
such that $P=A^{-1}P_0T$ and $Q=B^{-1}Q_0(T^{\top})^{-1}$.
So, ${\cal M}_R(k_1,k_2;m,s)$
forms an orbit of subspace pairs in $R^m$ under the action of $G$. $\qed$

\section{Representations of bilinear forms}
Let $n^{(b)}_{t\times m,u\times n}(A,B;R)$ be as in Definition~\ref{def1.1}.
Suppose $A\in{\cal B}^{m\times n}_R(r)$ and $B\in{\cal B}^{t\times u}_R(s)$, where $0\leq r\leq\min\{m,n\}$ and $0\leq s\leq\min\{t,u\}$.
By Lemma~\ref{lemma3.1},
$$n^{(b)}_{t\times m,u\times n}(A,B;R)=n^{(b)}_{t\times m,u\times n}(I^{m\times n}_r,I^{t\times u}_s;R).$$
In this section,  we deduce formulas for $n^{(b)}_{t\times m,u\times n}(I^{m\times n}_r,I^{t\times u}_s;R)$. We begin with two useful results.

\begin{lemma}\label{lemma2.7}{\rm(See \cite[Corollary~2.12]{Guo}).}
We have
$$|GL_{n}(R)|=|R|^{\frac{n(n-1)}{2}}\prod_{j=1}^{\ell}\prod_{i=0}^{n-1}(|R_j|^{n-i}-|M_j|^{n-i}).$$
\end{lemma}

There is an action of
$GL_m(R)\times GL_{n}(R)$ on ${\cal B}_{R}^{m\times n}$ defined as follows:
$$\begin{array}{ccc}
{\cal B}_{R}^{m\times n}\times (GL_m(R)\times GL_{n}(R)) & \longrightarrow & {\cal B}_{R}^{m\times n},\\
(X,(S,T)) &\longmapsto& S^{-1}XT.
\end{array}
$$

\begin{thm}\label{lemma3.2}
The set ${\cal B}_{R}^{m\times n}(r)$ is nonempty if and only if $0\leq r\leq \min\{m,n\}$.
Moreover, if ${\cal B}_{R}^{m\times n}(r)$ is nonempty, then it forms an orbit of matrices under
the action of $GL_m(R)\times GL_{n}(R)$ and
$$
|{\cal B}_{R}^{m\times n}(r)|=|R|^{\frac{r(r-1)}{2}}\prod_{j=1}^{\ell}\prod_{i=0}^{r-1}\frac{(|R_j|^{m-i}-|M_j|^{m-i})(|R_j|^{n-i}-|M_j|^{n-i})}
{|R_j|^{r-i}-|M_j|^{r-i}}.
$$
\end{thm}
\proof It is obvious that ${\cal B}_{R}^{m\times n}(r)$ is non-empty if and only if $0\leq r\leq \min\{m,n\}$.
For any $X\in{\cal B}_{R}^{m\times n}(r)$,
by Lemma~\ref{lemma3.1}, there exists an $(S,T)\in GL_m(R)\times GL_{n}(R)$ such that
$$S^{-1}XT=I^{m\times n}_r\in{\cal B}_{R}^{m\times n}(r).$$
So,  ${\cal B}_{R}^{m\times n}(r)$ forms an orbit of matrices under the action of
$GL_m(R)\times GL_{n}(R)$.

Next, we compute $|{\cal B}_{R}^{m\times n}(r)|$. Let ${\cal G}$ denote the stabilizer of
$I^{m\times n}_r$ in $GL_m(R)\times GL_{n}(R)$.
Then
\begin{equation}\label{eqna17}
|{\cal B}_{R}^{m\times n}(r)|=\frac{|GL_m(R)\times GL_{n}(R)|}{|{\cal G}|}.
\end{equation}
Let $(S,T)\in GL_m(R)\times GL_{n}(R)$ satisfy
\begin{equation}\label{eqna16}
S^{-1}I^{m\times n}_rT=I^{m\times n}_r.
\end{equation} Write $S$ and $T$ in the following block forms:
$$S=\bordermatrix{ &\hbox{\footnotesize{$r$}}  & \hbox{\footnotesize{$m-r$}}  \cr
&S_{11} & S_{12}\cr
&S_{21} & S_{22} }\hspace{-3pt}
{\footnotesize\begin{array}{c}
 r\\ m-r
\end{array}},\quad
T=\bordermatrix{ &\hbox{\footnotesize{$r$}}  & \hbox{\footnotesize{$n-r$}}  \cr
&T_{11} & T_{12}\cr
&T_{21} & T_{22} }\hspace{-3pt}
{\footnotesize\begin{array}{c}
 r\\ n-r
\end{array}}.
$$
From (\ref{eqna16}), we deduce
$$S_{11}=T_{11},\quad S_{21}=0_{m-r,r},\quad T_{12}=0_{r,n-r}.$$
It follows that
$$|{\cal G}|=|R|^{r(m+n-2r)}|GL_r(R)|\cdot|GL_{m-r}(R)|\cdot|GL_{n-r}(R)|.$$
By Lemma~\ref{lemma2.7} and (\ref{eqna17}), $|{\cal B}_{R}^{m\times n}(r)|$ is the desired result.
$\qed$

\begin{cor}\label{lemma3.2.2}{\rm (See \cite[Theorem~1.10]{Wan2}).}
If $R$ is the finite field $\mathbb{F}_q$, then
$$
|{\cal B}_{\mathbb{F}_q}^{m\times n}(r)|
=q^{\frac{r(r-1)}{2}}\prod_{i=0}^{r-1}\frac{(q^{m-i}-1)(q^{n-i}-1)}
{q^{r-i}-1}.
$$
\end{cor}

\begin{cor}\label{lemma3.3}{\rm(See \cite[Corollary~2.12]{Guo}).}
Let $0\leq m\leq n$. Then
$$
|{\cal B}_{R}^{m\times n}(m)|=|R|^{\frac{m(m-1)}{2}}\prod_{j=1}^{\ell}\prod_{i=0}^{m-1}(|R_j|^{n-i}-|M_j|^{n-i}).
$$
\end{cor}

\begin{thm}\label{lemma3.4}
Let $0\leq r\leq\min\{m,n\}$ and $0\leq s\leq \min\{t,u\}$. Then $r\geq s$ if and only if
$n^{(b)}_{t\times m,u\times n}(I^{m\times n}_r,I^{t\times u}_s;R)>0$. Moreover, if $r\geq s$, then
$$n^{(b)}_{t\times m,u\times n}(I^{m\times n}_r,I^{t\times u}_s;R)=|R|^{t(m-r)+u(n-r)}n^{(b)}_{t\times r,u\times r}(I_r,I^{t\times u}_s;R).$$
\end{thm}
\proof If $r\geq s$, then
$X_0=I^{t\times m}_s$ and $Y_0=I^{u\times n}_s$ satisfy $X_0I^{m\times n}_rY_0^{\top}=I^{t\times u}_s$.
Conversely, if $n^{(b)}_{t\times m,u\times n}(I^{m\times n}_r,I^{t\times u}_s;R)>0$,
then there exist $X\in R^{t\times m}$ and $Y\in R^{u\times n}$ such that $XI^{m\times n}_rY^{\top}=I^{t\times u}_s$,
which implies $r\geq s$ from (\ref{eqna3}) and (\ref{eqna6}).

Let $(X,Y)\in R^{t\times m}\times R^{u\times n}$ satisfy $XI^{m\times n}_rY^{\top}=I^{t\times u}_s$.
Write $X$ and $Y$ in the following block forms:
$$X=\bordermatrix{ &\hbox{\footnotesize{$r$}}  & \hbox{\footnotesize{$m-r$}}  \cr
&X_1 & X_2}\hspace{-3pt}
{\footnotesize\begin{array}{c}
 t
\end{array}},\quad
Y=\bordermatrix{ &\hbox{\footnotesize{$r$}}  & \hbox{\footnotesize{$n-r$}}  \cr
&Y_1 & Y_2}\hspace{-3pt}
{\footnotesize\begin{array}{c}
 u
\end{array}}.
$$
Then $XAY^{\top}=X_1I_rY_1^{\top}=I^{t\times u}_s$. Therefore, both $X_2$ and $Y_2$ can be arbitrary, and $X_1$ and $Y_1$ satisfy $X_1I_rY_1^{\top}=I^{t\times u}_s$.
Hence, the desired result follows. $\qed$

Thus our problem is reduced to compute $n^{(b)}_{t\times r,u\times r}(I_r,I^{t\times u}_s;R)$.

\begin{thm}\label{lemma3.5}
Let $0\leq s\leq\min\{r,t,u\}$. Then
\begin{eqnarray*}
n^{(b)}_{t\times r,u\times r}(I_r,I^{t\times u}_s;R)&=&
|R|^{s(r-s)+\frac{s(s-1)}{2}}\prod_{j=1}^{\ell}\prod_{i=0}^{s-1}(|R_j|^{r-i}-|M_j|^{r-i}) \\
&&\times n^{(b)}_{(t-s)\times(r-s),(u-s)\times(r-s)}(I_{r-s},0_{t-s,u-s};R).
\end{eqnarray*}
\end{thm}
\proof
Let $(X,Y)\in R^{t\times r}\times R^{u\times r}$ satisfy $XI_rY^{\top}=I^{t\times u}_s$.
Write $X$ and $Y$ in the following block forms:
$$X=\bordermatrix{ &\hbox{\footnotesize{$r$}}   \cr
&X_1 \cr
& X_2}\hspace{-3pt}
{\footnotesize\begin{array}{c}
 s\\
 t-s
\end{array}},\quad
Y=\bordermatrix{ &\hbox{\footnotesize{$r$}}   \cr
&Y_1 \cr
& Y_2}\hspace{-3pt}
{\footnotesize\begin{array}{c}
 s\\
 u-s
\end{array}}.
$$
From $XI_rY^{\top}=I^{t\times u}_s$, we deduce that
\begin{equation}\label{eqna14}
X_1Y_1^{\top}=I_s,\quad X_1Y_2^{\top}=0_{s,u-s},\quad X_2Y_1^{\top}=0_{t-s,s},\quad X_2Y_2^{\top}=0_{t-s,u-s}.
\end{equation}
By Lemma~\ref{lemma2.4} and (\ref{eqna1})-(\ref{eqna6}),
$X_1,Y_1\in{\cal B}_{R}^{s\times r}(s)$. We assert that for any $X_1\in {\cal B}_{R}^{s\times r}(s)$,
the number of choices for $(X_2,Y_1,Y_2)\in R^{(t-s)\times r}\times {\cal B}_{R}^{s\times r}(s)\times R^{(u-s)\times r}$ satisfying (\ref{eqna14}) is independent of the special choice of $X_1$.
Let $X_1,X_1'\in {\cal B}_{R}^{s\times r}(s)$. By Lemma~\ref{lemma2.4}, there exists a $T\in GL_r(R)$ such that $X_1'T=X_1$.
Assume that $X_2\in R^{(t-s)\times r},Y_1\in {\cal B}_{R}^{s\times r}(s)$ and $Y_2\in R^{(u-s)\times r}$ satisfy (\ref{eqna14}).
Let $$X_2'=X_2T,\quad Y_1'=Y_1(T^{\top})^{-1},\quad Y_2'=Y_2(T^{\top})^{-1}.$$
Then $X_1',X_2',Y_1'$ and $Y_2'$ also satisfy (\ref{eqna14}). So, the desired assertion follows.

By Corollary~\ref{lemma3.3}, there are
$$|{\cal B}_{R}^{s\times r}(s)|=|R|^{\frac{s(s-1)}{2}}\prod_{j=1}^{\ell}\prod_{i=0}^{s-1}(|R_j|^{r-i}-|M_j|^{r-i})$$
choices for $X_1$. Given any $X_1\in {\cal B}_{R}^{s\times r}(s)$,
we compute the number of choices for $(X_2,Y_1,Y_2)\in R^{(t-s)\times r}\times {\cal B}_{R}^{s\times r}(s)\times R^{(u-s)\times r}$ satisfying (\ref{eqna14}). Without loss of generality, we can choose $X_1=(I_s,0_{s,r-s})$.
From (\ref{eqna14}), we deduce
$$Y_1=\bordermatrix{ &\hbox{\footnotesize{$s$}}  &\hbox{\footnotesize{$r-s$}} \cr
&I & Y_{12} }\hspace{-3pt}
{\footnotesize\begin{array}{c}
 s
\end{array}},\quad
Y_2=\bordermatrix{ &\hbox{\footnotesize{$s$}}  &\hbox{\footnotesize{$r-s$}} \cr
&0 & Y_{22} }\hspace{-3pt}
{\footnotesize\begin{array}{c}
 u-s
\end{array}}.$$
Write $$X_2=\bordermatrix{ &\hbox{\footnotesize{$s$}}  &\hbox{\footnotesize{$r-s$}} \cr
&X_{21} & X_{22} }\hspace{-3pt}
{\footnotesize\begin{array}{c}
 t-s
\end{array}}.$$
From (\ref{eqna14}), we deduce
\begin{equation}\label{eqna15}
X_{21}+X_{22}Y_{12}^{\top}=0_{t-s,s},\quad X_{22}Y_{22}^{\top}=0_{t-s,u-s}.
\end{equation}
The number of choices for pairs $(X_{22},Y_{22})\in R^{(t-s)\times(r-s)}\times R^{(u-s)\times(r-s)}$ satisfying $X_{22}Y_{22}^{\top}=0_{t-s,u-s}$
is denoted by $$n^{(b)}_{(t-s)\times(r-s),(u-s)\times(r-s)}(I_{r-s},0_{t-s,u-s};R).$$
Given any pair $(X_{22},Y_{22})\in R^{(t-s)\times(r-s)}\times R^{(u-s)\times(r-s)}$ satisfying $X_{22}Y_{22}^{\top}=0_{t-s,u-s}$
and any matrix $Y_{12}\in R^{s\times(r-s)}$, there is a uniquely determined $X_{21}\in R^{(t-s)\times s}$ satisfying (\ref{eqna15}).
Therefore, the number of choices for $(X_2,Y_1,Y_2)\in R^{(t-s)\times r}\times {\cal B}_{R}^{s\times r}(s)\times R^{(u-s)\times r}$ satisfying (\ref{eqna14}) is equal to
\begin{equation}\label{eqna18}
|R|^{s(r-s)}n^{(b)}_{(t-s)\times(r-s),(u-s)\times(r-s)}(I_{r-s},0_{t-s,u-s};R).
\end{equation}
Therefore, $$ n^{(b)}_{t\times r,u\times r}(I_r,B;R)
=|{\cal B}_{R}^{s\times r}(s)|\cdot|R|^{s(r-s)}n^{(b)}_{(t-s)\times(r-s),(u-s)\times(r-s)}(I_{r-s},0_{t-s,u-s};R).$$
Thus the desired result follows. $\qed$

\begin{cor}\label{lemma3.6}
Let $r\geq s$. Then
$$n^{(b)}_{s\times r,s\times r}(I_r,I_s;R)=
|R|^{s(r-s)+\frac{s(s-1)}{2}}\prod_{j=1}^{\ell}\prod_{i=0}^{s-1}(|R_j|^{r-i}-|M_j|^{r-i}).
$$
\end{cor}

Combing Theorems~\ref{lemma3.4} and~\ref{lemma3.5}, we obtain the following result.

\begin{thm}\label{lemma3.7}
Let $0\leq r\leq\min\{m,n\}$ and $0\leq s\leq\min\{r,t,u\}$.
Then \begin{eqnarray*}
n^{(b)}_{t\times m,u\times n}(I^{m\times n}_r,I^{t\times u}_s;R)&=&
|R|^{t(m-r)+u(n-r)+s(r-s)+\frac{s(s-1)}{2}}\prod_{j=1}^{\ell}\prod_{i=0}^{s-1}(|R_j|^{r-i}-|M_j|^{r-i}) \\
&&\times n^{(b)}_{(t-s)\times(r-s),(u-s)\times(r-s)}(I_{r-s},0_{t-s,u-s};R).
\end{eqnarray*}
\end{thm}

\begin{cor}\label{lemma3.8}
Let $0\leq s\leq r\leq\min\{m,n\}$.
Then $$n^{(b)}_{s\times m,s\times n}(I^{m\times n}_r,I_s;R)=
|R|^{s(m+n-r-s)+\frac{s(s-1)}{2}}\prod_{j=1}^{\ell}\prod_{i=0}^{s-1}(|R_j|^{r-i}-|M_j|^{r-i}).   $$
\end{cor}

Now our problem is reduced to compute $n^{(b)}_{t\times m,u\times m}(I_m,0_{t,u};R)$. If $R$ is the finite field $\mathbb{F}_q$,
then formulas for $n^{(b)}_{t\times m,u\times m}(I_m,0_{t,u};\mathbb{F}_q)$ are obtained, see \cite[Proposition~4]{Wan} or \cite[Theorem~E.4]{Wan2}.   If $R$ is not a field, it is difficult to obtain formulas for $n^{(b)}_{t\times m,u\times m}(I_m,0_{t,u};R)$.

\begin{thm}\label{lemma3.9}
The number of pairs $(X,Y)\in {\cal B}_R^{t\times m}\times R^{u\times m}$ to the equation $XY^{\top}=0_{t,u}$ is equal to
$$\sum_{k=0}^{\min\{t,m\}}|R|^{u(m-k)+\frac{k(k-1)}{2}}\prod_{j=1}^{\ell}\prod_{i=0}^{r-1}\frac{(|R_j|^{t-i}-|M_j|^{t-i})(|R_j|^{m-i}-|M_j|^{m-i})}
{|R_j|^{k-i}-|M_j|^{k-i}}.$$
\end{thm}
\proof Let $X\in{\cal B}^{t\times m}_R(k)$, where $0\leq k\leq\min\{t,m\}$. By Theorem~\ref{lemma3.2},
$$|{\cal B}^{t\times m}_R(k)|=|R|^{\frac{k(k-1)}{2}}\prod_{j=1}^{\ell}\prod_{i=0}^{r-1}\frac{(|R_j|^{t-i}-|M_j|^{t-i})(|R_j|^{m-i}-|M_j|^{m-i})}
{|R_j|^{k-i}-|M_j|^{k-i}}.$$
Given any $X\in{\cal B}^{t\times m}_R(k)$, the number of matrices $Y\in R^{t\times m}$ satisfying $XY^{\top}=0_{t,u}$ is equal to
$|R|^{u(m-k)}$. Hence the desired result follows. $\qed$

\section{Representations of bilinear forms, continue}
Let $\widetilde{n}^{(b)}_{t\times m,u\times n}(A,B;R;k_1,k_2)$ be as in Definition~\ref{def1.2}.
Suppose $A\in GL_m(R)$ and $B\in{\cal B}^{t\times u}_R(s)$, where $0\leq s\leq\min\{t,u\}$.
By Lemma~\ref{lemma3.1},
\begin{equation}\label{new1}
\widetilde{n}^{(b)}_{t\times m,u\times m}(A,B;R;k_1,k_2)=\widetilde{n}^{(b)}_{t\times m,u\times m}(I_m,I^{t\times u}_s;R;k_1,k_2).
\end{equation}
In this section, we deduce formulas for $\widetilde{n}^{(b)}_{t\times m,u\times m}(I_m,I^{t\times u}_s;R;k_1,k_2)$.
We begin with some special cases.

\begin{thm}\label{lemma4.2}
Let $0\leq s\leq\min\{k_1,k_2\}$ and $k_1+k_2-s\leq m$. Then
\begin{eqnarray*}
&&\widetilde{n}^{(b)}_{k_1\times m,k_2\times m}(I_m,I^{k_1\times k_2}_s;R;k_1,k_2)
=|R|^{\frac{s(s-1)}{2}+s(m-s)}\prod_{j=1}^{\ell}\prod_{i=0}^{s-1}(|R_j|^{m-i}-|M_j|^{m-i})\\
&&\quad\quad\times\widetilde{n}^{(b)}_{(k_1-s)\times(m-s),(k_2-s)\times(m-s)}(I_{m-s},0_{k_1-s,k_2-s};R;k_1-s,k_2-s).
\end{eqnarray*}
\end{thm}
\proof Let $(X,Y)\in{\cal B}_R^{k_1\times m}(k_1)\times{\cal B}_R^{k_2\times m}(k_2)$
satisfy $XI_mY^{\top}=I^{k_1\times k_2}_s$.
Write $X$ and $Y$ in the following block forms:
$$X=\bordermatrix{ &\hbox{\footnotesize{$m$}}    \cr
&X_1 \cr
& X_2}\hspace{-3pt}
{\footnotesize\begin{array}{c}
 s \\ k_1-s
\end{array}},\quad
Y=\bordermatrix{ &\hbox{\footnotesize{$m$}}  \cr
&Y_1 \cr
& Y_2}\hspace{-3pt}
{\footnotesize\begin{array}{c}
 s \\ k_2-s
\end{array}}.
$$
Then \begin{equation}\label{new4}
X_1Y_1^{\top}=I_s,\quad X_1Y_2^{\top}=0_{s,k_2-s},\quad X_2Y_1^{\top}=0_{k_1-s,s}, \quad X_2Y_2^{\top}=0_{k_1-s,k_2-s}.
\end{equation}
From Lemma~\ref{lemma2.4} and (\ref{eqna1})-(\ref{eqna6}), we deduce $X_1,Y_1\in{\cal B}_R^{s\times m}(s)$. We assert that for any $X_1\in {\cal B}_{R}^{s\times m}(s)$,
the number of choices for $(X_2,Y_1,Y_2)$ satisfying $(X,Y)\in{\cal B}_R^{k_1\times m}(k_1)\times{\cal B}_R^{k_2\times m}(k_2)$ and (\ref{new4}) is independent of the special choice of $X_1$.
Let $(X',Y')\in{\cal B}_R^{k_1\times m}(k_1)\times{\cal B}_R^{k_2\times m}(k_2)$
satisfy the equation $X'I_mY'^{\top}=I^{k_1\times k_2}_s$. By Lemma~\ref{lemma4.1},
there exists a $T\in GL_m(R)$ such that $X'T=X$ and $Y'=Y(T^{\top})^{-1}$.
Write $X'$ and $Y'$ in the following block forms:
$$X'=\bordermatrix{ &\hbox{\footnotesize{$m$}}    \cr
&X'_1 \cr
& X'_2}\hspace{-3pt}
{\footnotesize\begin{array}{c}
 s \\ k_1-s
\end{array}},\quad
Y'=\bordermatrix{ &\hbox{\footnotesize{$m$}}  \cr
&Y'_1 \cr
& Y'_2}\hspace{-3pt}
{\footnotesize\begin{array}{c}
 s \\ k_2-s
\end{array}}.
$$
Then $$X_1'=X_1T,\quad X_2'=X_2T,\quad Y_1'=Y_1(T^{\top})^{-1},\quad Y_2'=Y_2(T^{\top})^{-1}.$$
So, $X_1',X_2',Y_1'$ and $Y_2'$ satisfy  (\ref{new4}). This proves our assertion.

By Corollary~\ref{lemma3.3}, there are
$$
|{\cal B}_{R}^{s\times m}(s)|=|R|^{\frac{s(s-1)}{2}}\prod_{j=1}^{\ell}\prod_{i=0}^{s-1}(|R_j|^{m-i}-|M_j|^{m-i})
$$
choices for $X_1$.  Given any $X_1\in {\cal B}_{R}^{s\times m}(s)$.
We compute the number of choices for $(X_2,Y_1,Y_2)$ satisfying $(X,Y)\in{\cal B}_R^{k_1\times m}(k_1)\times{\cal B}_R^{k_2\times m}(k_2)$ and (\ref{new4}). Without loss of generality, we can choose $X_1=(I_s,0_{s,m-s})$.
From $Y\in{\cal B}_R^{k_2\times m}(k_2)$, (\ref{new4}) and Lemma~\ref{lemma2.4}, we deduce that
$$Y_1=\bordermatrix{ &\hbox{\footnotesize{$s$}}  &\hbox{\footnotesize{$m-s$}} \cr
&I & Y_{12} }\hspace{-3pt}
{\footnotesize\begin{array}{c}
 s
\end{array}},\quad
Y_2=\bordermatrix{ &\hbox{\footnotesize{$s$}}  &\hbox{\footnotesize{$m-s$}} \cr
&0 & Y_{22} }\hspace{-3pt}
{\footnotesize\begin{array}{c}
 k_2-s
\end{array}},$$
where $Y_{12}\in R^{s\times(m-s)}$ and $Y_{22}\in{\cal B}_R^{(k_2-s)\times(m-s)}(k_2-s)$.
Write $$X_2=\bordermatrix{ &\hbox{\footnotesize{$s$}}  &\hbox{\footnotesize{$m-s$}} \cr
&X_{21} & X_{22} }\hspace{-3pt}
{\footnotesize\begin{array}{c}
 k_1-s
\end{array}}.$$
By $X\in{\cal B}_R^{k_1\times m}(k_1)$ and Lemma~\ref{lemma2.4},
$X_{21}\in R^{(k_1-s)\times s}$ and $X_{22}\in{\cal B}_R^{(k_1-s)\times (m-s)}(k_1-s)$. From (\ref{new4}), we deduce
\begin{equation}\label{new5}
X_{21}+X_{22}Y_{12}^{\top}=0_{k_1-s,s},\quad X_{22}Y_{22}^{\top}=0_{k_1-s,k_2-s}.
\end{equation}
The number of choices for pairs $(X_{22},Y_{22})$ satisfying $X_{22}Y_{22}^{\top}=0_{k_1-s,k_2-s}$
is denoted by $$\widetilde{n}^{(b)}_{(k_1-s)\times(m-s),(k_2-s)\times(m-s)}(I_{m-s},0_{k_1-s,k_2-s};R;k_1-s,k_2-s).$$
Given any pair $(X_{22},Y_{22})\in {\cal B}_R^{(k_1-s)\times (m-s)}(k_1-s)\times {\cal B}_R^{(k_2-s)\times(m-s)}(k_2-s)$ satisfying $X_{22}Y_{22}^{\top}=0_{k_1-s,k_2-s}$
and any matrix $Y_{12}\in R^{s\times(m-s)}$, there is a uniquely determined $X_{21}$ satisfying (\ref{new5}).
Therefore, the number of choices for $(X_2,Y_1,Y_2)$ is equal to
$$
|R|^{s(m-s)}\widetilde{n}^{(b)}_{(k_1-s)\times(m-s),(k_2-s)\times(m-s)}(I_{m-s},0_{k_1-s,k_2-s};R;k_1-s,k_2-s).
$$
Therefore,  the desired result follows. $\qed$

Our problem is reduced to compute $\widetilde{n}^{(b)}_{k_1\times m,k_2\times m}(I_m,0_{k_1,k_2};R;k_1,k_2)$.

\begin{thm}\label{lemma4.3}
Let $k_1,k_2\leq k_1+k_2\leq m$. Then
$$
\widetilde{n}^{(b)}_{k_1\times m,k_2\times m}(I_m,0_{k_1,k_2};R;k_1,k_2)
=|R|^{\frac{k_1(k_1-1)}{2}+\frac{k_2(k_2-1)}{2}}\prod_{j=1}^{\ell}\prod_{i=0}^{k_1+k_2-1}(|R_j|^{m-i}-|M_j|^{m-i}).
$$
\end{thm}
\proof Let $(X,Y)\in{\cal B}_R^{k_1\times m}(k_1)\times{\cal B}_R^{k_2\times m}(k_2)$
satisfy $XI_mY^{\top}=0_{k_1,k_2}$. Since $X\in{\cal B}^{k_1\times m}_R(k_1)$, by Corollary~\ref{lemma3.3}, there are
$$|{\cal B}^{k_1\times m}_R(k_1)|=|R|^{\frac{k_1(k_1-1)}{2}}\prod_{j=1}^{\ell}\prod_{i=0}^{k_1-1}(|R_j|^{m-i}-|M_j|^{m-i})$$
choices for $X$.
Given any $X\in{\cal B}^{k_1\times m}_R(k_1)$, by Lemma~\ref{lemma4.1},
the number of choices for $Y$ satisfying $Y\in{\cal B}_R^{k_2\times m}(k_2)$ and $XY^{\top}=0_{k_1,k_2}$ is independent of the special choice of $X$. By Lemma~\ref{lemma2.4}, we can assume that $X=(I_{k_1},0_{k_1,m-k_1})$. Write $Y$ in the following block form:
$$
Y=\bordermatrix{ &\hbox{\footnotesize{$k_1$}} &\hbox{\footnotesize{$m-k_1$}} \cr
&Y_1 & Y_2}\hspace{-3pt}
{\footnotesize\begin{array}{c}
  k_2
\end{array}}.
$$
From $Y\in{\cal B}_R^{k_2\times m}(k_2)$ and $XY^{\top}=0_{k_1,k_2}$, we deduce that
$$Y_1=0_{k_2, k_1}, \quad Y_2\in{\cal B}_R^{k_2\times(m-k_1)}(k_2),$$
where $k_1+k_2\leq m$. By Corollary~\ref{lemma3.3} again, there are
$$|{\cal B}^{k_2\times (m-k_1)}_R(k_2)|=|R|^{\frac{k_2(k_2-1)}{2}}\prod_{j=1}^{\ell}\prod_{i=0}^{k_2-1}(|R_j|^{m-k_1-i}-|M_j|^{m-k_1-i})$$
choices for $Y$. Hence the desired result follows. $\qed$

Combing Theorems~\ref{lemma4.2} and~\ref{lemma4.3}, we obtain the following result.

\begin{thm}\label{lemma4.4}
Let $0\leq s\leq\min\{k_1,k_2\}$ and $k_1+k_2-s\leq m$. Then
\begin{eqnarray*}
&&\widetilde{n}^{(b)}_{k_1\times m,k_2\times m}(I_m,I^{k_1\times k_2}_s;R;k_1,k_2)\\
&=&|R|^{\frac{s(s-1)}{2}+s(m-s)+\frac{(k_1-s)(k_1-s-1)}{2}+\frac{(k_2-s)(k_2-s-1)}{2}}\prod_{j=1}^{\ell}\prod_{i=0}^{k_1+k_2-s-1}(|R_j|^{m-i}-|M_j|^{m-i}).
\end{eqnarray*}
\end{thm}

Recall that ${\cal M}_R(k_1,k_2;m,s)$ is as in Section~2.
Let ${\cal S}_R(k_1,k_2;m,s)$ denote the set of all the matrix pairs $(X,Y)\in{\cal B}_R^{k_1\times m}(k_1)\times{\cal B}_R^{k_2\times m}(k_2)$
 satisfying $XI_mY^{\top}=I^{k_1\times k_2}_s$. Then its size is
 $\widetilde{n}^{(b)}_{k_1\times m,k_2\times m}(I_m,I^{k_1\times k_2}_s;R;k_1,k_2).$

\begin{lemma}\label{lemma4.1+}
Let $0\leq s\leq\min\{k_1,k_2\}$ and $k_1+k_2-s\leq m$. Then
$$|{\cal M}_R(k_1,k_2;m,s)|=\frac{\widetilde{n}^{(b)}_{k_1\times m,k_2\times m}(I_m,I^{k_1\times k_2}_s;R;k_1,k_2)}
{|R|^{s(k_1+k_2-2s)}|GL_s(R)|\cdot|GL_{k_1-s}(R)|\cdot|GL_{k_2-s}(R)|}.$$
\end{lemma}
\proof
If $(P_1,Q_1),(P_2,Q_2)\in {\cal S}_R(k_1,k_2;m,s)$, then there exist $U\in GL_{k_1}(R)$ and $V\in GL_{k_2}(R)$ such that
 $(P_1,Q_1)=(UP_2,VQ_2)$. From $P_1I_mQ_1^{\top}=P_2I_mQ_2^{\top}=I^{k_1\times k_2}_s$, we deduce that
 \begin{equation}\label{new6}
 UI^{k_1\times k_2}_sV^{\top}=I^{k_1\times k_2}_s.
 \end{equation}
Let ${\cal G}$ denote the stabilizer of
$I^{k_1\times k_2}_s$ in $GL_{k_1}(R)\times GL_{k_2}(R)$. For any $(U,V)\in{\cal G}$, $(U,V)\not=(I_{k_1},I_{k_2})$
implies $(UP_2,VQ_2)\not=(P_2,Q_2)$. Hence $$|{\cal M}_R(k_1,k_2;m,s)|
=\frac{\widetilde{n}^{(b)}_{k_1\times m,k_2\times m}(I_m,I^{k_1\times k_2}_s;R;k_1,k_2)}
{|{\cal G}|}.$$
Similar to the proof of Theorem~\ref{lemma3.2}, from (\ref{new6}) we deduce that
$$|{\cal G}|=|R|^{s(k_1+k_2-2s)}|GL_s(R)|\cdot|GL_{k_1-s}(R)|\cdot|GL_{k_2-s}(R)|.$$
Therefore, the desired result follows.
$\qed$

Combing Lemma~\ref{lemma4.1+} and Theorem~\ref{lemma4.4}, we obtain the following result.

\begin{cor}\label{lemma4.5}
Let $0\leq s\leq\min\{k_1,k_2\}$ and $k_1+k_2-s\leq m$. Then
\begin{eqnarray*}
&&|{\cal M}_R(k_1,k_2;m,s)|=|R|^{s(m-k_1-k_2+s)}\\
&&\times \prod_{j=1}^{\ell}\frac{\prod\limits_{i=0}^{k_1+k_2-s-1}(|R_j|^{m-i}-|M_j|^{m-i})}{\prod\limits_{i=1}^{s}(|R_j|^{i}-|M_j|^{i})
\prod\limits_{i=1}^{k_1-s}(|R_j|^{i}-|M_j|^{i})
\prod\limits_{i=1}^{k_2-s}(|R_j|^{i}-|M_j|^{i})}.
\end{eqnarray*}
\end{cor}

Let ${\cal S}_{R}(t,u;m,s;k_1,k_2)$ denote the set of all pairs
$(X,Y)\in {\cal B}^{t\times m}_R(k_1)\times{\cal B}^{u\times m}_R(k_2)$ satisfying
$XI_mY^{\top}\in{\cal B}^{t\times u}_R(s).$ From (\ref{new1}), we deduce that
\begin{equation}\label{new2}
|{\cal S}_{R}(t,u;m,s;k_1,k_2)|
=\widetilde{n}^{(b)}_{t\times m,u\times m}(I_m,I^{t\times u}_s;R;k_1,k_2)\cdot|{\cal B}^{t\times u}_R(s)|.
\end{equation}

\begin{thm}\label{lemma5.1}
The set ${\cal S}_{R}(t,u;m,s;k_1,k_2)$ is nonempty if and only if
\begin{equation}\label{new7}
 0\leq s\leq k_1\leq t,\quad 0\leq s\leq k_2\leq u,\quad k_1+k_2-s\leq m.
\end{equation}
If ${\cal S}_{R}(t,u;m,s;k_1,k_2)$ is nonempty,
then the matrix pair $(X,Y)\in{\cal B}_R^{t\times m}(k_1)\times {\cal B}_R^{u\times m}(k_2)$
satisfies $XI_mY^{\top}\in{\cal B}^{t\times u}_R(s)$,
if and only if there exists a subspace pair $(P,Q)$ of type $(k_1,k_2;m,s)$ in $R^m$ such that $X$ is a $t\times m$ matrix representation of $P$ and
$Y$ is a $u\times m$ matrix representation of $Q$.
\end{thm}
\proof Suppose that (\ref{new7}) holds. Choose
$$X_0=\bordermatrix{ &\hbox{\footnotesize{$s$}}  &\hbox{\footnotesize{$k_1-s$}}
&\hbox{\footnotesize{$k_2-s$}} &\hbox{\footnotesize{$\tau$}}\cr
&I & 0 & 0 & 0 \cr
& 0 & I & 0 & 0\cr
&0&0&0&0}\hspace{-3pt}
{\footnotesize\begin{array}{c}
 s \\ k_1-s \\ t-k_1
\end{array}},\quad
Y_0=\bordermatrix{ &\hbox{\footnotesize{$s$}}  &\hbox{\footnotesize{$k_1-s$}}
&\hbox{\footnotesize{$k_2-s$}} &\hbox{\footnotesize{$\tau$}}\cr
&I & 0 & 0 & 0 \cr
& 0 & 0 & I & 0\cr
&0&0&0&0 }\hspace{-3pt}
{\footnotesize\begin{array}{c}
 s \\ k_2-s \\ u-k_2
\end{array}},$$
where $\tau=m-k_1-k_2+s\geq 0$. Then $X_0I_mY_0^{\top}=I^{t\times u}_s\in{\cal B}^{t\times u}_R(s)$.
It follows that ${\cal S}_{R}(t,u;m,s;k_1,k_2)$ is nonempty.

Conversely, suppose that ${\cal S}_{R}(t,u;m,s;k_1,k_2)$ is nonempty.
If the matrix pair $(X,Y)\in{\cal B}_R^{t\times m}(k_1)\times {\cal B}_R^{u\times m}(k_2)$
satisfies $XI_mY^{\top}\in{\cal B}^{t\times u}_R(s)$. From (\ref{eqna3}) and (\ref{eqna6}), we deduce that $0\leq s\leq k_1\leq t$ and $0\leq s\leq k_2\leq u$. Let $P$ (resp. $Q$) be the $R$-module of $R^{m}$ generated by the rows of $X$ (resp. $Y$). From Lemma~\ref{lemma2.6}, we deduce that $P$ (resp. $Q$) is a $k_1$-subspace (resp. $k_2$-subspace)  of $R^{m}$.
From (\ref{eqna3}) and (\ref{eqna6}), we deduce that there are $A\in{\cal B}^{t\times k_1}_R(k_1)$ and $B\in{\cal B}^{u\times k_2}_R(k_2)$ such that $X=AP$ and $Y=BQ$. By Lemma~\ref{lemma2.5}, there exist $A'\in R^{t\times(t-k_1)}$ and $B'\in R^{u\times(u-k_2)}$ such that $T=(A,A')\in GL_t(R)$ and $S=(B,B')\in GL_u(R)$. Then
$$X=AP=T\left(\begin{array}{c}
P \\ 0_{t-k_1,m}
\end{array}\right),\quad Y=BQ=S\left(\begin{array}{c}
Q \\ 0_{u-k_2,m}
\end{array}\right).$$ and $$XI_mY^{\top}
=T\left(\begin{array}{cc}
PI_mQ^{\top} & 0_{k_1,u-k_2}\\   0_{t-k_1,k_2}  &  0_{t-k_1,u-k_2}
\end{array}\right)S^{\top}\in{\cal B}^{t\times u}_R(s).$$
By (\ref{eqna2}) and (\ref{eqna5}), $PI_mQ^{\top}\in{\cal B}^{k_1\times k_2}_R(s)$, which implies $(P,Q)\in{\cal M}_R(k_1,k_2;m,s)$,
$X$ is a $t\times m$ matrix representation of $P$ and
$Y$ is a $u\times m$ matrix representation of $Q$. By Lemma~\ref{lemma4.1},  $k_1+k_2-s\leq m$.

If there exists a subspace pair $(P,Q)$ of type $(k_1,k_2;m,s)$ such that $X$ is a $t\times m$ matrix representation of $P$ and
$Y$ is a $u\times m$ matrix representation of $Q$, then $PI_mQ^{\top}\in{\cal B}^{k_1\times k_2}_R(s)$,
$X\in{\cal B}^{t\times m}_R(k_1)$ and $Y\in{\cal B}^{u\times m}_R(k_2)$ by Lemma~\ref{lemma2.6}.
From (\ref{eqna3}) and (\ref{eqna6}), we deduce that
there exist  $A\in {\cal B}_R^{t\times k_1}$ and $B\in{\cal B}_R^{u\times k_2}$ such that
 $X=AP$ and $Y=BQ$. By Lemma~\ref{lemma2.5}, there exist $A'\in R^{t\times(t-k_1)}$ and $B'\in R^{u\times(u-k_2)}$ such that $T=(A,A')\in GL_t(R)$ and $S=(B,B')\in GL_u(R)$. Then
$$X=AP=T\left(\begin{array}{c}
P \\ 0_{t-k_1,m}
\end{array}\right),\quad Y=BQ=S\left(\begin{array}{c}
Q \\ 0_{u-k_2,m}
\end{array}\right).$$ and $$XI_mY^{\top}
=T\left(\begin{array}{cc}
PI_mQ^{\top} & 0_{k_1,u-k_2}\\   0_{t-k_1,k_2}  &  0_{t-k_1,u-k_2}
\end{array}\right)S^{\top}\in{\cal B}^{t\times u}_R(s).$$
Therefore, the matrix pair $(X,Y)\in{\cal B}_R^{t\times m}(k_1)\times {\cal B}_R^{u\times m}(k_2)$
satisfies $XI_mY^{\top}\in{\cal B}^{t\times u}_R(s)$. $\qed$

\begin{thm}\label{lemma5.2}
Suppose that (\ref{new7}) holds. Then
\begin{eqnarray*}
&&\widetilde{n}^{(b)}_{t\times m,u\times m}(I_m,I^{t\times u}_s;R;k_1,k_2)\\
&=&|R|^{s(m-k_1-k_2+s)+\frac{k_1(k_1-1)}{2}+\frac{k_2(k_2-1)}{2}-\frac{s(s-1)}{2}}\prod_{j=1}^{\ell}\prod_{i=0}^{k_1+k_2-s-1}(|R_j|^{m-i}-|M_j|^{m-i})\\
&&\times \prod_{i=0}^{k_1-s-1}\frac{|R_j|^{t-s-i}-|M_j|^{t-s-i}}{|R_j|^{k_1-s-i}-|M_j|^{k_1-s-i}}
\prod_{i=0}^{k_2-s-1}\frac{|R_j|^{u-s-i}-|M_j|^{u-s-i}}{|R_j|^{k_2-s-i}-|M_j|^{k_2-s-i}}.
\end{eqnarray*}
\end{thm}
\proof Let $(P,Q)$ be any given subspace pair of type $(k_1,k_2;m,s)$ in $R^m$.
Let ${\cal S}_{R}(t,u;P,Q)$
denote the set of all pairs
$(X,Y)$, such that $X$ is a $t\times m$ matrix representation of $P$ and
$Y$ is a  $u\times m$ matrix representation of $Q$. Define
$$\begin{array}{ccc}
\sigma:{\cal S}_{R}(t,u;P,Q) &\longrightarrow &  {\cal B}^{t\times k_1}_R(k_1)\times {\cal B}^{u\times k_2}_R(k_2),\\
(X,Y)& \longmapsto & (A,B)
\end{array}$$
if $X=AP$ and $Y=BQ$.
Suppose $\sigma(X,Y)=(A,B)$ and $\sigma(X',Y')=(A',B')$. By Lemma~\ref{lemma2.4}, we have
\begin{eqnarray*}
&&(X,Y)=(X',Y')\Leftrightarrow (AP,BQ)=(A'P,B'Q)\\
&\Leftrightarrow& (A,B)=(A',B')\Leftrightarrow\sigma(X,Y)=\sigma(X',Y'),
\end{eqnarray*}
which implies that $\sigma$ is injective. For any $(A,B)\in{\cal B}^{t\times k_1}_R(k_1)\times{\cal B}^{u\times k_2}_R(k_2)$, by  the proof of Theorem~\ref{lemma5.1},
there exist $T\in GL_t(R)$ and $S\in GL_u(R)$ such that
$$AP=T\left(\begin{array}{c}
P \\ 0_{t-k_1,m}
\end{array}\right)\in{\cal B}^{t\times m}_R(k_1),\quad BQ=S\left(\begin{array}{c}
Q \\ 0_{u-k_2,m}
\end{array}\right)\in {\cal B}^{u\times m}_R(k_2).$$
Then $API_m(BQ)^{\top}\in{\cal B}^{t\times u}_R(s)$ and $\sigma(AP,BQ)=(A,B)$,
which implies that $\sigma$ is surjective.
So, $\sigma $ is bijective. By Theorem~\ref{lemma5.1}, we have
\begin{equation}\label{new8}
|{\cal S}_{R}(t,u;m,s;k_1,k_2)|=|{\cal M}_R(k_1,k_2;m,s)|
\cdot|{\cal B}^{t\times k_1}_R(k_1)|\cdot|{\cal B}^{u\times k_2}_R(k_2)|.
\end{equation}
From (\ref{new2}) and (\ref{new8}), we deduce that
$$\widetilde{n}^{(b)}_{t\times m,u\times m}(I_m,I^{t\times u}_s;R;k_1,k_2)=\frac{|{\cal M}_R(k_1,k_2;m,s)|
\cdot|{\cal B}^{t\times k_1}_R(k_1)|\cdot|{\cal B}^{u\times k_2}_R(k_2)|}
{|{\cal B}^{t\times u}_R(s)|}.$$
By Theorem~\ref{lemma3.2}, Corollaries~\ref{lemma3.3} and~\ref{lemma4.5}, the desired result follows. $\qed$

\section{Concluding remarks}
Wan \cite{Wan,Wan2} obtained formulas for $n^{(b)}_{t\times m,u\times m}(I_m,0_{t,u};\mathbb{F}_q)$. If $R$ is not a field, it seems interesting to
compute  $n^{(b)}_{t\times m,u\times m}(I_m,0_{t,u};R)$.
Wei and Zheng \cite{Wei} obtained formulas for
$\widetilde{n}^{(b)}_{t\times m,u\times n}(I^{m\times n}_r,I^{t\times u}_s;\mathbb{F}_q;k_1,k_2)$.
It seems interesting to discuss similar problems in $R$.

\section*{Acknowledgments}
This research is supported by the Natural Science Foundation of Hebei Province  (A2026408011)
 and the Scientific Research Project of Institutions of Higher Education in Hebei Province
(ZC2026076).


\begin{thebibliography}{00}
\bibitem{Atiyah}
M.F. Atiyah, I.G. MacDonald, Introduction to Commutative Algebra, Addison-Wesley Publishing Co., Reading,
Mass.-London-Don Mills, Ontario, 1969.

\bibitem{Brown}
W.C. Brown, Matrices over Commutative rings, Marcel Dekker, New York/Basel/Hong Kong, 1993.


\bibitem{Cohn}
P.M. Cohn,  Free Ideal Rings and Localization in General Rings, Cambridge University Press,
Cambridge, 2006.

\bibitem{Cohn2}
P.M. Cohn, Free Ring and Their Relations, second edition, Academic Press, London, 1985.


\bibitem{Guo}
J. Guo, J. Liu, Q. Xu, Vector spaces over finite commutative rings, Util. Math.
126 (2026) 83--103.

\bibitem{Hodges2}
J.H. Hodges, Representations by bilinear forms in a finite field, Duke Math. J. 22 (1955) 497--509.

\bibitem{Hodges}
J.H. Hodges, A bilinear matrix equation over a finite field, Duke Math. J. 31 (1964) 661--666.



\bibitem{McCoy}
N.H. McCoy, Rings and Ideals, Menasha, George Banta Company, Inc., 1948.



\bibitem{Wan}
Z. Wan, Representations of forms by forms in a finite field, Finite Fields Appl. 1 (1995) 297--325.

\bibitem{Wan2}
Z. Wan, Geometry of Classical Groups over Finite Fields, second edition, Science Press, Beijing/New York, 2002.

\bibitem{Wei}
H. Wei, X. Zheng, The number of solutions to the bilinear matrix equation
over a finite field, J. Statist. Plann. Inference, 94 (2001) 359--369.



\end{thebibliography}
\end{document}